\documentclass[a4paper,fleqn]{cas-sc}

\usepackage[numbers]{natbib}

\usepackage{graphicx}%
\usepackage{multirow}%
\usepackage{amsmath,amssymb,amsfonts}%
\usepackage{amsthm}%
\usepackage{mathrsfs}%
\usepackage[title]{appendix}%
\usepackage{xcolor}%
\usepackage{textcomp}%
\usepackage{manyfoot}%
\usepackage{booktabs}%
\usepackage{algorithm}%
\usepackage{algorithmicx}%
\usepackage{algpseudocode}%
\usepackage{listings}%
\usepackage{amssymb}
\usepackage{eurosym}
\usepackage{amsfonts}
\usepackage{amsmath}
\usepackage{caption, subcaption}
\usepackage{float}
\usepackage{enumerate}\usepackage{enumitem}
\usepackage{color}\usepackage{float}
\usepackage{xcolor, colortbl}
\newtheorem{theorem}{Theorem}
\newtheorem{lemma}[theorem]{Lemma}%
\newtheorem{remark}[theorem]{Remark}

\usepackage{tikz}
\usepackage{tcolorbox}
\usetikzlibrary{patterns}

\def\tsc#1{\csdef{#1}{\textsc{\lowercase{#1}}\xspace}}
\tsc{WGM}
\tsc{QE}

\begin{document}
\let\WriteBookmarks\relax
\def\floatpagepagefraction{1}
\def\textpagefraction{.001}



\title [mode = title]{Componentwise localization of periodic solutions for first order differential systems} 



%

\author[1,2]{Andrei Stan}[
orcid=0000-0002-4903-4119]
\affiliation[1]{organization={Faculty of Mathematics and Computer Science, Babeș-Bolyai
University},
            city={Cluj-Napoca},
            postcode={400084}, 
            country={Romania}}
\affiliation[2]{organization={Tiberiu Popoviciu
Institute of Numerical Analysis, Romanian Academy},
               city={Cluj-Napoca},
            postcode={400110}, 
            country={Romania}}

\ead{andrei.stan@ubbcluj.ro}





\credit{}











\begin{abstract}
We study the existence and componentwise localization of positive
periodic solutions for systems of first-order differential equations, using a
componentwise compression--expansion fixed point theorem in products of cones.
The cones are generated by the solution operators of the associated linear
periodic equations, so their elements satisfy both a pointwise Harnack inequality
and a Harnack-type estimate involving a functional. This functional and
the supremum norm define the sets where the solutions are localized. The
approach is particularly useful when the nonlinearities have suitable convexity or
concavity properties, since Jensen's inequality can then be applied.
\end{abstract}




\maketitle

\section{Introduction}

The existence and localization of solutions for nonlinear differential
equations and systems can often be studied by means of fixed point theorems in
cones. Such results typically require certain conditions to be verified on the
boundary of a conical domain, as in Krasnosel'skii-type fixed point theorems
or in results based on the fixed point index. In this context, the choice of the
cone and of the functionals defining the corresponding conical domain plays an
essential role, since it determines to what extent the properties of the
nonlinearities can be exploited in the verification of these boundary
conditions.

The incorporation of properties satisfied by solutions into the choice of the
cone is a well-known idea in the literature (see, e.g., \cite{guo}) and has
subsequently been developed in several directions. For example, inequalities
of the form
\begin{equation*}
u(t)\geq c\|u\|_\infty,
\end{equation*}
which typically arise in the study of ordinary differential equations, are
Harnack-type inequalities on suitable subdomains 
Therefore, a similar idea can be used for elliptic equations through Moser--Harnack
inequalities (see, e.g., \cite{p1,p2}). Other developments include the incorporation of nonlocal
boundary conditions into the definition of the cone, as well as the use of
affine cones (see, e.g., \cite{g1,g2,g3}).


The main novelty of the present paper lies in the choice of the cones and of
the functionals used for the localization of solutions. The cones are defined
as the closures of the images of the set of nonnegative continuous periodic
functions under the solution operators associated with the corresponding
linear equations. Consequently, their elements inherit the Harnack-type
inequalities satisfied by the solutions of these linear problems. In our analysis, we use both the usual
pointwise Harnack inequality and a second Harnack-type estimate involving an
$L^p$ functional. This functional is then used, together with the supremum
norm, to define the conical sets in which the solutions are localized. This
framework proves to be particularly useful when the nonlinearities contain
components with suitable convexity or concavity properties, since
Jensen-type inequalities allow such components to be evaluated at averaged
$L^p$ arguments when verifying the boundary conditions.

The structure of the paper is as follows. Section~2 contains the abstract
fixed point result, the Harnack-type inequalities for the associated linear
periodic equation, and the Jensen-type inequalities used in the sequel.
Section~3 contains the main existence and localization results, with the
convex and concave cases treated separately. Finally, Section~4 presents
examples illustrating the applicability of the results.

\section{Preliminaries}

\subsection{Abstract fixed point result}
Let $(X_i,|\cdot|_i)$, $i=1,2$, be Banach spaces, let $K_i\subset X_i$ be
cones (closed and convex sets such that $\mathbb{R}_+K\subset K$ and $K\cap (-K)=\{0\}$), and let $r=(r_1,r_2),\, R=(R_1,R_2)\in\mathbb{R}^2,$ $0<r_i<R_i$ $(i=1,2).$
Additionally, let $\varphi_i,\psi_i:X_i\to\mathbb{R}_+$ be continuous functionals
satisfying:
\begin{description}

\item[(F1)]
There exist $c_{\varphi_i},c_{\psi_i}>0$ such that
\begin{equation*}
c_{\varphi_i}|w|_i\leq \varphi_i(w),
\quad
c_{\psi_i}|w|_i\leq \psi_i(w),
\quad \text{for all }w\in K_i;
\end{equation*}

\item[(F2)]
One has
\begin{equation*}
\varphi_i(\lambda w)\leq \lambda\varphi_i(w),
\quad
\psi_i(\lambda w)\leq \lambda\psi_i(w),
\quad \text{for all }\lambda\in[0,1)
\text{ and }w\in K_i.
\end{equation*}
\end{description}

Set
\begin{equation*}
\Omega_{r_i}^{\varphi_i}
:=
\left\{
w\in K_i:\varphi_i(w)<r_i
\right\},
\quad
\Omega_{R_i}^{\psi_i}
:=
\left\{
w\in K_i:\psi_i(w)<R_i
\right\},
\end{equation*}
and define
\begin{equation*}
K_{rR}^{\varphi,\psi}
:=
\left(
\Omega_{R_1}^{\psi_1}
\setminus
\overline{\Omega}_{r_1}^{\varphi_1}
\right)
\times
\left(
\Omega_{R_2}^{\psi_2}
\setminus
\overline{\Omega}_{r_2}^{\varphi_2}
\right),
\end{equation*}
where we denoted $\varphi=(\varphi_1,\varphi_2), \, \psi=(\psi_1,\psi_2)$.

Our arguments are based on the following componentwise
compression--expansion fixed point theorem, proved in
\cite[Theorem~4.1]{jorge}.

\begin{theorem}
\label{teorema_index}
Assume that $\overline{\Omega}_{r_i}^{\varphi_i}\subset\Omega_{R_i}^{\psi_i}$
for $i=1,2$, and let
\begin{equation*}
T=(T_1,T_2):\overline{K}_{rR}^{\varphi,\psi}\to K_1\times K_2
\end{equation*}
be a compact mapping such that, for each $i\in\{1,2\}$, one of the following
conditions holds in $\overline{K}_{rR}^{\varphi,\psi}$:
\begin{description}

\item[(A)]
\begin{list}{}{\setlength{\leftmargin}{2.5em}
               \setlength{\labelwidth}{2em}
               \setlength{\labelsep}{0.5em}}
    \item[(1$^\circ$)]
   $\varphi_i(T_i(u_1,u_2))>r_i$ whenever $\varphi_i(u_i)=r_i$;
\vspace{0.5mm}
    \item[(2$^\circ$)]
  $\psi_i(T_i(u_1,u_2))<R_i$ whenever $\psi_i(u_i)=R_i$;
\end{list}

\vspace{1mm}

\item[(B)]
\begin{list}{}{\setlength{\leftmargin}{2.5em}
               \setlength{\labelwidth}{2em}
               \setlength{\labelsep}{0.5em}}
    \item[(1$^\circ$)]
   $\varphi_i(T_i(u_1,u_2))<r_i$ whenever $\varphi_i(u_i)=r_i$;
\vspace{0.5mm}
    \item[(2$^\circ$)]
    $\psi_i(T_i(u_1,u_2))>R_i$ whenever $\psi_i(u_i)=R_i$.
\end{list}

\end{description}

Then $T$ has at least one fixed point.
\end{theorem}
\subsection{Harnack-type inequalities}
Let $\omega>0$ be fixed, and denote by
\begin{equation*}
C_\omega(\mathbb{R}\times\mathcal{D};\mathbb{R})
:=
\left\{
u\in C(\mathbb{R}\times\mathcal{D};\mathbb{R}) :
u(\cdot,x)\text{ is $\omega$-periodic for every }x\in\mathcal{D}
\right\}
\end{equation*}
the space of continuous real-valued functions on
$\mathbb{R}\times\mathcal{D}$ that are $\omega$-periodic with respect to the first variable. In the subsequent, by $C_\omega(\mathbb{R})$ we understand the set of $\omega$ periodic continuous functions from $\mathbb{R}$  endowed with the supremum norm $\|u\|_\infty=\max_{[0,\omega]}|u(t)|$. 

Next, let $a\in C_\omega(\mathbb{R})$  with  $\int_0^\omega a(t)\,dt>0,$
let $h\in C(\mathbb{R};\mathbb{R})$, and consider the equation
\begin{equation}\label{ec liniara}
u'(t)+a(t)u(t)=h(t),\quad t\in\mathbb{R}.
\end{equation}
We now present  several relations related to equation \eqref{ec liniara} that will be used in the subsequent analysis.
\begin{lemma}\label{lema proprietati}
The following properties hold:
\begin{description}

\item[(a1)]
For each 
$h\in C_\omega(\mathbb{R})$, equation \eqref{ec liniara}
has a unique $\omega$-periodic solution, given by
\begin{equation*}
u(t)
=
\int_t^{t+\omega} H(t,s)h(s)\,ds,
\qquad t\in\mathbb{R},
\end{equation*}
where
\begin{equation*}
H(t,s)
=
\frac{\exp\left(\int_t^s a(\tau)\,d\tau\right)}
{\exp\left(\int_0^\omega a(\tau)\,d\tau\right)-1}.
\end{equation*}

\item[(a2)]
For each 
$h\in C_\omega(\mathbb{R};\mathbb{R}_+)$, the solution $u$ of the equation \eqref{ec liniara}
satisfies the Harnack-type inequality
\begin{equation*}
u(t)\ge C\|u\|_\infty\quad
\left( t\in\mathbb{R}\right),
\end{equation*}
where
\begin{equation*}
C:=\frac{m}{M}\in(0,1),
\end{equation*}
and
\begin{align*}
m
&:=
\min\left\{
H(t,s):
0\le t\le\omega,\quad t\le s\le t+\omega
\right\}>0,
\\
M
&:=
\max\left\{
H(t,s):
0\le t\le\omega,\quad t\le s\le t+\omega
\right\}>0.
\end{align*}
\item[(a3)]
For each $p>0$ there exists $\widetilde C(p)>0$ such that, for any
$h\in C_\omega(\mathbb{R};\mathbb{R}_+)$, the solution $u$ of
equation \eqref{ec liniara} satisfies
\begin{equation*}
\|u\|_{L^p(0,\omega)}
\ge
\widetilde C(p)\|u\|_\infty,
\end{equation*}
where
\begin{equation*}
\|u\|_{L^p(0,\omega)}
:=
\left(
\int_0^\omega u(t)^p\,dt
\right)^{1/p}.
\end{equation*}
\end{description}
\end{lemma}
\begin{proof}
Relations (a1) and (a2) follow by standard computations  (see, e.g., \cite{andra_stan,precup}).

We now prove (a3). Let $h\in C(\mathbb{R};\mathbb{R}_+)$ be $\omega$-periodic, and let $u$
be the corresponding $\omega$-periodic solution of \eqref{ec liniara}.
Choose now $t_M\in[0,\omega]$ such that $u(t_M)=\|u\|_\infty.$ Since
\begin{equation*}
u'(t)+a(t)u(t)=h(t)\ge0,
\end{equation*}one  has
\begin{equation*}
\frac{d}{dt}
\left[
u(t)
\exp\left(\int_{t_M}^t a(\tau)\,d\tau\right)
\right]
\ge0.
\end{equation*}
Thus, for every $t\in[t_M,t_M+\omega]$,
\begin{equation*}
u(t)
\ge
u(t_M)
\exp\left(-\int_{t_M}^t a(\tau)\,d\tau\right)
=
\|u\|_\infty
\exp\left(-\int_{t_M}^t a(\tau)\,d\tau\right).
\end{equation*}
Using the $\omega$-periodicity of $u$, it follows that
\begin{align*}
\|u\|_{L^p(0,\omega)}^p
&=
\int_{t_M}^{t_M+\omega}u(t)^p\,dt\\
&\ge
\|u\|_\infty^p
\int_{t_M}^{t_M+\omega}
\exp\left(
-p\int_{t_M}^t a(\tau)\,d\tau
\right)dt\\
&\ge
\widetilde C(p)^p\|u\|_\infty^p,
\end{align*}
where we denoted 
\begin{equation*}
\widetilde C(p)
:=
\min_{t\in[0,\omega]}
\left(
\int_t^{t+\omega}
\exp\left(
-p\int_t^s a(\tau)\,d\tau
\right)ds
\right)^{1/p}>0.
\end{equation*}
\end{proof}
Before proceeding, let us make a few remarks about the constant
$\widetilde C(p)$.

\begin{lemma}\label{lemma-Ctilde}
For every $p>0$, the constant $\widetilde C(p)$ has the following properties:
\begin{description}

\item[(i)]
It admits the representation
\begin{equation}\label{reprezentare wildetilede C}
\widetilde C(p)
=
\min_{t\in[0,\omega]}
\left(
\int_t^{t+\omega}
\left(
\frac{H(s,t+\omega)}{H(t,t+\omega)}
\right)^p ds
\right)^{1/p};
\end{equation}

\item[(ii)]
One has
\begin{equation*}
C\omega^{1/p}<\widetilde C(p)<\omega^{1/p};
\end{equation*}

\item[(iii)]
The mapping
\begin{equation*}
p\mapsto \omega^{-1/p}\widetilde C(p)
\end{equation*}
is nondecreasing on $(0,\infty)$.

\end{description}
\end{lemma}

\begin{proof}
(i) By the definition of $H$,
\begin{equation*}
\exp\left(-p\int_t^s a(\tau)\,d\tau\right)
=
\left(
\frac{H(s,t+\omega)}{H(t,t+\omega)}
\right)^p
\qquad (t\leq s\leq t+\omega),
\end{equation*}
and \eqref{reprezentare wildetilede C} follows.

(ii) From \eqref{reprezentare wildetilede C} and
\begin{equation*}
\frac{H(s,t+\omega)}{H(t,t+\omega)}\geq C
\qquad (t\leq s\leq t+\omega),
\end{equation*}
with strict inequality on a set of positive measure, we obtain
\begin{equation*}
\widetilde C(p)>C\omega^{1/p}.
\end{equation*}
To prove the upper estimate, let
\begin{equation*}
A:=\int_0^\omega a(t)\,dt>0
\end{equation*}
and set
\begin{equation*}
Q_p(t):=\int_t^{t+\omega}
\exp\left(-p\int_t^s a(\tau)\,d\tau\right)ds.
\end{equation*}
Note that \begin{align*}
Q_p(t+\omega)
&=\int_{t+\omega}^{t+2\omega}
\exp\left(-p\int_{t+\omega}^s a(\tau)\,d\tau\right)ds\\
&=\int_t^{t+\omega}
\exp\left(-p\int_{t+\omega}^{\theta+\omega}a(\tau)\,d\tau\right)d\theta\\
&=\int_t^{t+\omega}
\exp\left(-p\int_t^\theta a(\tau)\,d\tau\right)d\theta\\
&=Q_p(t),
\end{align*}
so the function $Q_p$ is $\omega$ periodic. 
A direct computation gives
\begin{equation*}
Q_p'(t)=e^{-pA}-1+pa(t)Q_p(t).
\end{equation*}
Since $Q_p(t)>0$ for all $t\in [0,\omega]$, one has
\begin{equation*}
    \frac{Q_p'(t)}{Q_p(t)}=pa(t)+ \frac{e^{-pA}-1}{Q_p(t)},
\end{equation*}
and by integration over $[0,\omega]$ yields 
\begin{equation*}
    \int_0^\omega \frac{Q_p'(t)}{Q_p(t)}dt=pA+(e^{-pA}-1)\int_0^\omega\frac{dt}{Q_p(t)}.
\end{equation*}
The periodicity of $Q_p$ guarantees that the left-hand side of the above relation is zero, so
\begin{equation*}
\int_0^\omega\frac{dt}{Q_p(t)}
=
\frac{pA}{1-e^{-pA}}.
\end{equation*}
Therefore, 
\begin{equation*}
\frac{1}{\widetilde C(p)^p}
=
\max_{t\in[0,\omega]}\frac{1}{Q_p(t)}
\geq
\frac{1}{\omega}\int_0^\omega\frac{dt}{Q_p(t)}
=
\frac{pA}{\omega(1-e^{-pA})},
\end{equation*}
which immediately implies
\begin{equation*}
\widetilde C(p)
\leq
\left(
\omega\frac{1-e^{-pA}}{pA}
\right)^{1/p}
<
\omega^{1/p}.
\end{equation*}

(iii) Using the monotonicity of the $L^p$-means with respect to $p$, that is (see, e.g., \cite[Proposition~6.12]{folland}) \begin{equation*} \left( \frac{1}{\omega}\int_0^\omega w(t)^p\,dt \right)^{1/p} \le \left( \frac{1}{\omega}\int_0^\omega w(t)^q\,dt \right)^{1/q} \end{equation*} for every $w\in C([0,\omega];\mathbb{R}_+)$ and $0<p<q<\infty$, we  deduce that the mapping \begin{equation*} p\mapsto \omega^{-1/p}\widetilde C(p) \end{equation*} is nondecreasing on $(0,\infty)$.
\end{proof}
\begin{remark}
The upper estimate $\widetilde C(p)<\omega^{1/p}$ can also be obtained directly. Define
\begin{equation*}
b(t):=\int_0^t a(\tau)\,d\tau-\frac{A}{\omega}t,
\end{equation*}
and choose $t_0\in[0,\omega]$ such that $b(t_0)=\min_{[0,\omega]}b(\cdot)$. Since $b$ is $\omega$-periodic, for each $s\in[t_0,t_0+\omega]$ we have
\begin{equation*}
\int_{t_0}^s a(\tau)\,d\tau
=
\frac{A}{\omega}(s-t_0)+b(s)-b(t_0)
\geq
\frac{A}{\omega}(s-t_0),
\end{equation*}
which yields
\begin{align*}
\widetilde C(p)^p
&\leq Q_p(t_0)
\leq
\int_{t_0}^{t_0+\omega}
\exp\left(-\frac{pA}{\omega}(s-t_0)\right)ds=
\omega\frac{1-e^{-pA}}{pA}
<
\omega.
\end{align*}
\end{remark}
We conclude this section with a generalization of Jensen's inequality given by McShane  \cite[p. 523]{convex} 
\begin{lemma}
Let $a<b$ be real numbers, let
$w_i\in C([a,b];\mathbb{R}_+)$, $i=1,2$, and let
$\Phi\colon \mathbb{R}_+^2\to\mathbb{R}$ be convex. Then
\begin{equation}\label{jensen2}
\Phi\left(
\frac{1}{b-a}\int_a^b w_1(t)\,dt,
\frac{1}{b-a}\int_a^b w_2(t)\,dt
\right)
\leq
\frac{1}{b-a}\int_a^b \Phi(w_1(t),w_2(t))\,dt.
\end{equation}
\end{lemma}

\section{Main results}

For $i=1,2$, let $f_i\in C_\omega(\mathbb{R}^3)$ satisfy
$f_i(\cdot)\ge0$ on $\mathbb{R}\times \mathbb{R}_+^2$, let
$a_i\in C_\omega(\mathbb{R})$ be such that
$\int_0^\omega a_i(t)\,dt>0$, and consider the system
\begin{equation}\label{siste}
\begin{cases}
u_1'(t)+a_1(t)u_1(t)=f_1(t,u_1(t),u_2(t)),\\
u_2'(t)+a_2(t)u_2(t)=f_2(t,u_1(t),u_2(t)),
\end{cases}
\qquad t\in\mathbb{R}.
\end{equation}
Our aim is to establish the existence of a positive $\omega$-periodic solution
to the above problem within a conical set.
To this end,  let
\begin{equation*}
H_i(t,s)
=
\frac{\exp\left(\int_t^s a_i(\tau)\,d\tau\right)}
{\exp\left(\int_0^\omega a_i(\tau)\,d\tau\right)-1}>0,
\qquad t,s\in\mathbb{R},
\end{equation*}
and define the solution (linear) operators
\begin{equation*}
L_i:C_\omega(\mathbb{R})\to C_\omega(\mathbb{R}),
\qquad
(L_iw)(t)
:=
\int_t^{t+\omega}H_i(t,s)w(s)\,ds.
\end{equation*}
Then system \eqref{siste} can be written as the fixed point equation
\begin{equation*}
(u_1,u_2)=T(u_1,u_2),
\end{equation*}
where
\begin{equation*}
T=(T_1,T_2):
C_\omega(\mathbb{R})^2\to C_\omega(\mathbb{R})^2
\end{equation*}
and
\begin{equation*}
T_i(u_1,u_2)(t)
=
L_i\bigl(f_i(\cdot,u_1(\cdot),u_2(\cdot))\bigr)(t)
=
\int_t^{t+\omega}
H_i(t,s)f_i(s,u_1(s),u_2(s))\,ds,
\quad t\in\mathbb{R}.
\end{equation*}
Routine computations show that the operators $T_i$ are well defined and
completely continuous, and that every fixed point of $T$ is an
$\omega$-periodic solution of system \eqref{siste}.

In the sequel, let $p>0$ and consider the cones
\begin{equation}\label{Ki}
K_i
:=
\overline{
L_i\left(C_\omega(\mathbb{R};\mathbb{R}_+)\right)
}^{\|\cdot\|_\infty},
\qquad i=1,2.
\end{equation}
Since $L_i$ is linear and positive, each $K_i$ is a closed convex cone,
$K_i\neq\{0\}$ and $K_i\subset C_\omega(\mathbb{R};\mathbb{R}_+)$. Moreover,
every $w\in K_i$ satisfies
\begin{equation}\label{Harnack K_i}
w(t)\geq C_i\|w\|_\infty \quad (t\in\mathbb{R}),
\qquad
\left(\int_0^\omega w(t)^p\,dt\right)^{1/p}
\geq
\widetilde C_i(p)\|w\|_\infty,
\end{equation}
where $C_i$ and $\widetilde C_i(p)$ are the constants appearing in the
Harnack inequalities (a2) and (a3), respectively, for the corresponding
linear equations. Indeed, let $w\in K_i$. Then there exist
$h_n\in C_\omega(\mathbb{R};\mathbb{R}_+)$ such that $w_n:=L_ih_n\to w$
uniformly on $\mathbb{R}$. By Lemma~\ref{lema proprietati}, each $w_n$
satisfies \eqref{Harnack K_i}. Clearly, $w_n(t)\to w(t)$ for every
$t\in\mathbb{R}$, $w_n^p\to w^p$
uniformly on $[0,\omega]$ and $\|w_n\|_\infty\to\|w\|_\infty$, so
\begin{equation*}
\int_0^\omega w_n(t)^p\,dt\to\int_0^\omega w(t)^p\,dt.
\end{equation*}
Letting $n\to\infty$ in \eqref{Harnack K_i} written for $w_n$, we obtain
\eqref{Harnack K_i} for $w$.

\begin{lemma}
The cone $K_1\times K_2$ is invariant under the operator $T=(T_1,T_2)$, i.e.,
\begin{equation*}
T(K_1\times K_2)\subset K_1\times K_2.
\end{equation*}
\end{lemma}

\begin{proof}
Let $(u_1,u_2)\in K_1\times K_2$. Since $K_i\subset
C_\omega(\mathbb{R};\mathbb{R}_+)$ and
$f_i(t,x,y)\geq0$ for all $t\in\mathbb{R}$ and $x,y\geq0$, the function
\begin{equation*}
s\mapsto f_i(s,u_1(s),u_2(s))
\end{equation*}
belongs to $C_\omega(\mathbb{R};\mathbb{R}_+)$. Therefore,
\begin{equation*}
T_i(u_1,u_2)
=
L_i\bigl(f_i(\cdot,u_1(\cdot),u_2(\cdot))\bigr)
\in
L_i\left(C_\omega(\mathbb{R};\mathbb{R}_+)\right)
\subset K_i,
\end{equation*}
and hence
\begin{equation*}
T(K_1\times K_2)\subset K_1\times K_2.
\end{equation*}
\end{proof}

In the rest of this section, for $i=1,2$, we assume that
\begin{equation*}
f_i(t,x,y)=h_i(x,y)+g_i(t,x,y),
\qquad t\in\mathbb{R},\quad x,y\geq0,
\end{equation*}
where $h_i,g_i$ are continuous functions, and $h_i(x,y)\geq0$ and $g_i(t,x,y)\geq0$ for all $t\in\mathbb{R}$ and
$x,y\geq0$.  

Let $0<r_i<R_i<\infty$ $(i=1,2)$. For each $i=1,2$, we introduce the following sets and quantities, which are
used in the subsequent results:
\begin{align*}
\mathcal A_1^r
&:=[0,\omega]\times[C_1r_1/\omega^{1/p},r_1/\widetilde C_1(p)]
\times[C_2r_2/\omega^{1/p},R_2],
\\
\mathcal A_2^r
&:=[0,\omega]\times[C_1r_1/\omega^{1/p},R_1]
\times[C_2r_2/\omega^{1/p},r_2/\widetilde C_2(p)],
\\
\mathcal A_1^R
&:=[0,\omega]\times[C_1R_1,R_1]\times[C_2r_2/\omega^{1/p},R_2],
\\
\mathcal A_2^R
&:=[0,\omega]\times[C_1r_1/\omega^{1/p},R_1]\times[C_2R_2,R_2],
\\
\mathcal I_1
&:=[r_2/\omega^{1/p},R_2],
\qquad
\mathcal I_2
:=[r_1/\omega^{1/p},R_1],
\\[1mm]
\mathcal B_1^r
&:=[0,\omega]\times[C_1r_1,r_1]\times[C_2r_2,R_2/\widetilde C_2(p)],
\\
\mathcal B_2^r
&:=[0,\omega]\times[C_1r_1,R_1/\widetilde C_1(p)]\times[C_2r_2,r_2],
\\
\mathcal B_1^R
&:=[0,\omega]\times[C_1R_1/\omega^{1/p},R_1/\widetilde C_1(p)]
\times[C_2r_2,R_2/\widetilde C_2(p)],
\\
\mathcal B_2^R
&:=[0,\omega]\times[C_1r_1,R_1/\widetilde C_1(p)]
\times[C_2R_2/\omega^{1/p},R_2/\widetilde C_2(p)],
\\
\mathcal J_1
&:=[\widetilde C_2(p)r_2/\omega^{1/p},R_2/\omega^{1/p}],
\qquad
\mathcal J_2
:=[\widetilde C_1(p)r_1/\omega^{1/p},R_1/\omega^{1/p}],
\\[1mm]
\overline{\mathcal H}_i
&:=\max_{t\in[0,\omega]}\int_t^{t+\omega}H_i(t,s)\,ds,
\\[1mm]
\underline{f}_i
&:=\min_{\mathcal A_i^R}f_i,
\quad
\overline{f}_i
:=\max_{\mathcal A_i^R}f_i,
\\[1mm]
\underline{g}_i
&:=\min_{\mathcal A_i^r}g_i,
\quad
\overline{g}_i
:=\max_{\mathcal A_i^r}g_i,
\\[1mm]
\underline{h}_1
&:=\min_{y\in\mathcal I_1}h_1\left(r_1/\omega^{1/p},y\right),
\quad
\overline{h}_1
:=\max_{y\in\mathcal I_1}h_1\left(r_1/\omega^{1/p},y\right),
\\[1mm]
\underline{h}_2
&:=\min_{x\in\mathcal I_2}h_2\left(x,r_2/\omega^{1/p}\right),
\quad
\overline{h}_2
:=\max_{x\in\mathcal I_2}h_2\left(x,r_2/\omega^{1/p}\right),
\\[1mm]
\underset{\sim}{f_i}
&:=\min_{\mathcal B_i^r}f_i,
\quad
\overset{\sim}{f_i}
:=\max_{\mathcal B_i^r}f_i,
\\[1mm]
\underset{\sim}{g_i}
&:=\min_{\mathcal B_i^R}g_i,
\quad
\overset{\sim}{g_i}
:=\max_{\mathcal B_i^R}g_i,
\\[1mm]
\underset{\sim}{h_1}
&:=\min_{y\in\mathcal J_1}h_1\left(R_1/\omega^{1/p},y\right),
\quad
\overset{\sim}{h_1}
:=\max_{y\in\mathcal J_1}h_1\left(R_1/\omega^{1/p},y\right),
\\[1mm]
\underset{\sim}{h_2}
&:=\min_{x\in\mathcal J_2}h_2\left(x,R_2/\omega^{1/p}\right),
\quad
\overset{\sim}{h_2}
:=\max_{x\in\mathcal J_2}h_2\left(x,R_2/\omega^{1/p}\right),
\\[1mm]
\underline{G}_i(t)
&:=\omega\underline{h}_i\min_{s\in[t,t+\omega]}H_i(t,s)
+\underline{g}_i\int_t^{t+\omega}H_i(t,s)\,ds,
\qquad t\in[0,\omega],
\\[1mm]
\overline{G}_i(t)
&:=\omega\overline{h}_i\max_{s\in[t,t+\omega]}H_i(t,s)
+\overline{g}_i\int_t^{t+\omega}H_i(t,s)\,ds,
\qquad t\in[0,\omega],
\\[1mm]
\underset{\sim}{G_i}(t)
&:=\omega\underset{\sim}{h_i}\min_{s\in[t,t+\omega]}H_i(t,s)
+\underset{\sim}{g_i}\int_t^{t+\omega}H_i(t,s)\,ds,
\qquad t\in[0,\omega],
\\[1mm]
\overset{\sim}{G_i}(t)
&:=\omega\overset{\sim}{h_i}\max_{s\in[t,t+\omega]}H_i(t,s)
+\overset{\sim}{g_i}\int_t^{t+\omega}H_i(t,s)\,ds,
\qquad t\in[0,\omega].
\end{align*}

\subsection{Convex term}

Our first condition concerns functions $h_i$:
\begin{description}

\item[(H1)]
For $i=1,2$, the function
\begin{equation*}
(x,y)\mapsto h_i\left(x^{1/p},y^{1/p}\right)
\end{equation*}
is convex on $\mathbb{R}_+^2$.
\end{description}

\subsubsection{Compression conditions}

Assume that $r_i<\widetilde C_i(p)R_i$ $(i=1,2)$, set
$r=(r_1,r_2)$ and $R=(R_1,R_2)$, and define
$\varphi_i,\psi_i\colon K_i\to\mathbb{R}_+$ by
\begin{equation*}
\varphi_i(w):=\|w\|_{L^p(0,\omega)}
=\left(\int_0^\omega w(t)^p\,dt\right)^{1/p},
\qquad
\psi_i(w):=\|w\|_\infty.
\end{equation*}
Clearly, $\varphi_i$ and $\psi_i$ are continuous and satisfy conditions
{\rm (F1)} and {\rm (F2)} on $K_1$ and $K_2$, with $c_{\varphi_i}=\widetilde C_i(p)$ and
$c_{\psi_i}=1$, respectively.
Moreover,
\begin{equation*}
\overline{\Omega}_{r_i}^{\varphi_i}
\subset
\Omega_{R_i}^{\psi_i}.
\end{equation*}
Indeed, for any $w\in\overline{\Omega}_{r_i}^{\varphi_i}$, by
\eqref{Harnack K_i}, one has
\begin{equation*}
\psi_i(w)
=\|w\|_\infty
\leq
\frac{\varphi_i(w)}{\widetilde C_i(p)}
\leq
\frac{r_i}{\widetilde C_i(p)}
<R_i,
\end{equation*}
that is, $w\in \Omega_{R_i}^{\psi_i}$.

\smallskip

Now we are ready to prove the first main result of this paper.

\begin{theorem}\label{t1}
Assume that {\rm (H1)} holds and, in addition,

\begin{description}

\item[(H2)]
For $i=1,2$, one has
\begin{equation*}
\varphi_i(\underline{G}_i)>r_i \quad \,\,\text{ and }\,\,\quad
\overline{f}_i\,\overline{\mathcal H}_i< R_i.
\end{equation*}

\end{description}

Then system \eqref{siste} has at least one positive $\omega$-periodic solution
$(u_1,u_2)$ such that,
\begin{equation*}
r_i\leq \|u_i\|_{L^p(0,\omega)}
\qquad\text{and}\qquad
\|u_i\|_\infty\leq R_i.
\end{equation*}
\end{theorem}

\begin{proof}
We apply Theorem~\ref{teorema_index} with $X_i=C_\omega(\mathbb{R})$ and the
cones $K_i$ given by \eqref{Ki}.

Note that, for any $(u_1,u_2)\in\overline{K}_{rR}^{\varphi,\psi}$ and $i=1,2$,
one has
\begin{align}
u_i(t)&\in\left[C_i r_i/\omega^{1/p},R_i\right],
\quad \text{for all }t\in\mathbb{R}, \label{u(t)}\\
\varphi_i(u_i)&\in\left[r_i,\omega^{1/p}R_i\right]. \nonumber
\end{align}
Indeed, for every $t\in\mathbb{R}$,
\begin{equation*}
\frac{C_i r_i}{\omega^{1/p}}
\leq \frac{C_i}{\omega^{1/p}}\|u_i\|_{L^p(0,\omega)}
\leq C_i\|u_i\|_\infty
\leq u_i(t)
\leq \|u_i\|_\infty
\leq R_i,
\end{equation*}
while
\begin{equation*}
r_i\leq \varphi_i(u_i)=\|u_i\|_{L^p(0,\omega)}
\leq \omega^{1/p}\|u_i\|_\infty
\leq \omega^{1/p}R_i.
\end{equation*}
In addition, if $\varphi_i(u_i)=r_i$, then
\begin{equation*}
\|u_i\|_\infty
\leq
\frac{\varphi_i(u_i)}{\widetilde C_i(p)}
=
\frac{r_i}{\widetilde C_i(p)},
\end{equation*}
so the localization in \eqref{u(t)} can be sharpened to
\begin{equation}\label{ut sharp}
u_i(t)\in
\left[
C_i r_i/\omega^{1/p},
r_i/\widetilde C_i(p)
\right],
\quad \text{for all }t\in\mathbb{R}.
\end{equation}

We now verify condition (A)(1$^\circ$) of Theorem~\ref{teorema_index} for
the first component. Let $(u_1,u_2)\in \overline{K}_{rR}^{\varphi,\psi}$ be
such that $\varphi_1(u_1)=r_1$. We aim to show that
\begin{equation}\label{A1 prima componenta}
\varphi_1\left(T_1(u_1,u_2)\right)>r_1.
\end{equation}
Using \eqref{u(t)} and \eqref{ut sharp}, one clearly has,
\begin{align*}
T_1(u_1,u_2)(t)
&=\int_t^{t+\omega}H_1(t,s)f_1(s,u_1(s),u_2(s))\,ds
\\
&\geq
\min_{s\in[t,t+\omega]}H_1(t,s)
\int_t^{t+\omega}h_1(u_1(s),u_2(s))\,ds
+
\int_t^{t+\omega}H_1(t,s)g_1(s,u_1(s),u_2(s))\,ds
\\
&\geq
\min_{s\in[t,t+\omega]}H_1(t,s)
\int_t^{t+\omega}h_1(u_1(s),u_2(s))\,ds
+
\underline{g}_1\int_t^{t+\omega}H_1(t,s)\,ds.
\end{align*}
In order to estimate the first term from the right hand side of the above inequality we apply Jensen's inequality \eqref{jensen2} to the convex function
\begin{equation*}
\Phi(x,y):=h_1(x^{1/p},y^{1/p}).
\end{equation*}
Thus, we obtain
\begin{align*}
\int_t^{t+\omega}h_1(u_1(s),u_2(s))\,ds
&=\int_t^{t+\omega}\Phi(u_1(s)^p,u_2(s)^p)\,ds
\\
&\geq
\omega h_1\left(
\left(\frac{1}{\omega}\int_t^{t+\omega}u_1(s)^p\,ds\right)^{1/p},
\left(\frac{1}{\omega}\int_t^{t+\omega}u_2(s)^p\,ds\right)^{1/p}
\right)
\\
&=
\omega h_1\left(
\frac{r_1}{\omega^{1/p}},
\frac{\varphi_2(u_2)}{\omega^{1/p}}
\right)
\geq \omega\underline{h}_1.
\end{align*}
Consequently,
\begin{equation*}
T_1(u_1,u_2)(t)\geq \underline{G}_1(t)\geq0,
\qquad t\in[0,\omega],
\end{equation*}
which immediately implies
\begin{equation*}
\varphi_1(T_1(u_1,u_2))
\geq \varphi_1(\underline{G}_1)>r_1,
\end{equation*}
so \eqref{A1 prima componenta} holds. Analogously,
$\varphi_2(T_2(u_1,u_2))>r_2$ whenever $\varphi_2(u_2)=r_2$, whence condition
(A)(1$^\circ$) holds for $i=1,2$.

To verify condition (A)(2$^\circ$), let
$(u_1,u_2)\in \overline{K}_{rR}^{\varphi,\psi}$ satisfy
$\psi_1(u_1)=\|u_1\|_\infty=R_1$. Then, by \eqref{Harnack K_i} and
\eqref{u(t)}, $u_1(t)\in[C_1R_1,R_1]$ and
$u_2(t)\in[C_2r_2/\omega^{1/p},R_2]$, so
$f_1(s,u_1(t),u_2(t))\leq\overline{f}_1$. This yields
\begin{equation*}
T_1(u_1,u_2)(t)
=\int_t^{t+\omega}H_1(t,s)f_1(s,u_1(s),u_2(s))\,ds
\leq \overline{f}_1\int_t^{t+\omega}H_1(t,s)\,ds
\leq \overline{f}_1\,\overline{\mathcal H}_1,
\end{equation*}
that is $\psi_1(T_1(u_1,u_2))=\|T_1(u_1,u_2)\|_\infty<R_1$. Analogously,
$\|T_2(u_1,u_2)\|_\infty<R_2$ whenever $\psi_2(u_2)=R_2$.

Therefore, all the conditions of Theorem~\ref{teorema_index} are satisfied, and
$T$ has a fixed point $(u_1,u_2)\in\overline{K}_{rR}^{\varphi,\psi}$. 
\end{proof}

\subsubsection{Expansion conditions}

We aim the use  the expansion conditions {\rm (B)} of
Theorem~\ref{teorema_index}. However, in the setting of the previous subsection,  the Jensen's inequality yield the opposite inequality on the lower boundary $\|\cdot\|_{L^p(0,\omega)}$. We resolve this by
interchanging the roles of the two functionals. Thus, in the subsequent discussion,
\begin{equation*}
\varphi_i:=\|\cdot\|_\infty,
\qquad
\psi_i:=\|\cdot\|_{L^p(0,\omega)}.
\end{equation*}
As before, $\varphi_i$ and $\psi_i$ are continuous and satisfy conditions
{\rm (F1)} and {\rm (F2)}, with $c_{\varphi_i}=1$ and
$c_{\psi_i}=\widetilde C_i(p)$, respectively. Here, we assume
$\omega^{1/p}r_i<R_i$ $(i=1,2)$, and observe that
\begin{equation*}
\overline{\Omega}_{r_i}^{\varphi_i}\subset\Omega_{R_i}^{\psi_i},
\qquad i=1,2.
\end{equation*}
Indeed, for any $w\in\overline{\Omega}_{r_i}^{\varphi_i}$, one has
$\|w\|_\infty\le r_i$, so
\begin{equation*}
\psi_i(w)
\le
\omega^{1/p}\|w\|_\infty
\le
\omega^{1/p}r_i
<R_i.
\end{equation*}
In this case, the conical set $K_{rR}^{\varphi,\psi}$  takes the form
\begin{equation*}
K_{rR}^{\varphi,\psi}
=
\left\{
(u_1,u_2)\in K_1\times K_2:
\|u_i\|_\infty>r_i,\,\,
\|u_i\|_{L^p(0,\omega)}<R_i,\quad i=1,2
\right\}.
\end{equation*}

\begin{theorem}\label{t convex expansion}
Assume that {\rm (H1)} holds and, in addition,

\begin{description}
\item[(H3)]
For $i=1,2$, one has
\begin{equation*}
\overset{\sim}{f_i}\,\overline{\mathcal H}_i<r_i \quad \,\,\text{ and }\,\,\quad\psi_i(\underset{\sim}{G_i})>R_i.
\end{equation*}

\end{description}

Then system \eqref{siste} has at least one positive $\omega$-periodic solution
$(u_1,u_2)$ such that, 
\begin{equation*}
\|u_i\|_\infty\geq r_i,
\qquad
\|u_i\|_{L^p(0,\omega)}\leq R_i.
\end{equation*}
\end{theorem}

\begin{proof}
We apply Theorem~\ref{teorema_index} for the expansion case {\rm (B)}. 

For any $(u_1,u_2)\in\overline{K}_{rR}^{\varphi,\psi}$, we have
\begin{align*}
u_i(t)&\in
\left[
C_i r_i,R_i/\widetilde C_i(p)
\right],
\quad \text{for all }t\in\mathbb{R}, \label{u(t) concave}\\
\psi_i(u_i)
&\in
\left[
\widetilde C_i(p)r_i,R_i
\right].
\end{align*}
Indeed, by \eqref{Harnack K_i}
\begin{equation*}
C_ir_i
\le C_i\|u_i\|_\infty
\le u_i(t)
\le \|u_i\|_\infty
\le \frac{\psi_i(u_i)}{\widetilde C_i(p)}
\le \frac{R_i}{\widetilde C_i(p)},
\end{equation*}
and
$$\widetilde C_i(p)r_i\le\widetilde C_i(p)\|u_i\|_\infty\le\psi_i(u_i)\le R_i.$$
Moreover, if $\psi_i(u_i)=R_i$, then
$\|u_i\|_\infty\ge\omega^{-1/p}\psi_i(u_i)=R_i/\omega^{1/p}$, whence
\begin{equation}\label{u(t) sharp concav}
u_i(t)\in\left[C_iR_i/\omega^{1/p},R_i/\widetilde C_i(p)\right],
\quad \text{for all }t\in\mathbb{R}.
\end{equation}

We first verify condition (B)(1$^\circ$) for $i=1$. Assume that
$\|u_1\|_\infty=r_1$.  Since \begin{equation*}
    u_1(t)\in [C_1r_1,r_1] \quad \,\,\text{ and }\,\,\quad u_2(t)\in [C_2r_2,R_2/\widetilde C_2(p)],
\end{equation*}
we estimate
\begin{equation*}
T_1(u_1,u_2)(t)
=\int_t^{t+\omega}H_1(t,s)f_1(s,u_1(s),u_2(s))\,ds
\leq\overset{\sim}{f_1}\int_t^{t+\omega}H_1(t,s)\,ds
\leq\overset{\sim}{f_1}\,\overline{\mathcal H}_1<r_1.
\end{equation*}Analogously,
$\|T_2(u_1,u_2)\|_\infty<r_2$ whenever $\|u_2\|_\infty=r_2$, so condition
(B)(1$^\circ$) holds for $i=1,2$.

\smallskip

Next, we verify condition (B)(2$^\circ$) for $i=1$. Suppose that
$\psi_1(u_1)=R_1$. 
Applying Jensen's inequality \eqref{jensen2} to the convex function
$\Phi(x,y):=h_1(x^{1/p},y^{1/p})$, we estimate
\begin{equation*}
\int_t^{t+\omega}h_1(u_1(s),u_2(s))\,ds
=\int_t^{t+\omega}\Phi(u_1(s)^p,u_2(s)^p)\,ds
\geq
\omega h_1\left(
\frac{R_1}{\omega^{1/p}},
\frac{\psi_2(u_2)}{\omega^{1/p}}
\right)
\geq\omega\underset{\sim}{h_1}.
\end{equation*}
Therefore,
\begin{align*}
T_1(u_1,u_2)(t)
&\geq
\min_{s\in[t,t+\omega]}H_1(t,s)
\int_t^{t+\omega}h_1(u_1(s),u_2(s))\,ds
+\underset{\sim}{g_1}\int_t^{t+\omega}H_1(t,s)\,ds\\&
=\underset{\sim}{G_1}(t),
\end{align*}
whence 
\begin{equation*}
\psi_1(T_1(u_1,u_2))
\geq\psi_1(\underset{\sim}{G_1})
>R_1.
\end{equation*} 
Analogously, $\psi_2(T_2(u_1,u_2))>R_2$ whenever $\psi_2(u_2)=R_2$, so
condition (B)(2$^\circ$) holds for $i=1,2$.

Thus, all the conditions of Theorem~\ref{teorema_index} are satisfied, and
$T$ has a fixed point $(u_1,u_2)\in\overline{K}_{rR}^{\varphi,\psi}$.
\end{proof}

\subsection{Concave term}

In the sequel, we analyze the case when $h_i$ are of concave type.
\begin{description}

\item[(H4)]
For $i=1,2$, the function
\begin{equation*}
(x,y)\mapsto h_i\left(x^{1/p},y^{1/p}\right)
\end{equation*}
is concave on $\mathbb{R}_+^2$.
\end{description}

\subsubsection{Compression conditions}

We take $\varphi_i$, $\psi_i$, $r_i$ and $R_i$ as in
Theorem~\ref{t convex expansion}, that is,
\begin{equation*}
\varphi_i(w)=\|w\|_\infty,
\qquad
\psi_i(w)=\|w\|_{L^p(0,\omega)},
\qquad
\omega^{1/p}r_i<R_i
\quad (i=1,2).
\end{equation*}

\begin{theorem}\label{t concave}
Assume that {\rm (H4)} holds and, in addition,

\begin{description}

\item[(H5)]
For $i=1,2$, one has 
\begin{equation*}
\underset{\sim}{f_i}\,
\overline{\mathcal H}_i
> r_i \quad \,\,\text{ and }\,\,\quad \psi_i\left(\overset{\sim}{G_i}\right)<R_i.
\end{equation*}

\end{description}

Then system \eqref{siste} has at least one positive $\omega$-periodic solution
$(u_1,u_2)$ such that,
\begin{equation*}
\|u_i\|_\infty\geq r_i,
\qquad
\|u_i\|_{L^p(0,\omega)}\leq R_i.
\end{equation*}
\end{theorem}

\begin{proof}
We apply Theorem~\ref{teorema_index} for the compression case.

Assume that
$\|u_1\|_\infty=r_1$. Then, since \begin{equation*}
    u_1(t)\in[C_1r_1,r_1] \quad \,\, \text{ and }\quad \,\, u_2(t)\in [c_2r_2, R_2/\widetilde C_2(p)],
\end{equation*} we have \begin{equation*}
\|T_1(u_1,u_2)\|_\infty
\geq
T_1(u_1,u_2)(t_0)
=
\int_{t_0}^{t_0+\omega}
H_1(t_0,s)f_1(s,u_1(s),u_2(s))\,ds
\geq
\underset{\sim}{f_1}\,
\overline{\mathcal H}_1
> r_1,
\end{equation*}
 where $t_0$ is such that 
\begin{equation*}
\overline{\mathcal H}_1
=
\int_{t_0}^{t_0+\omega}H_1(t_0,s)\,ds.
\end{equation*}
Analogously, $\|T_2(u_1,u_2)\|_\infty>r_2$ whenever $\|u_2\|_\infty=r_2$, so
condition (A)(1$^\circ$) holds for $i=1,2$.

We now verify condition (A)(2$^\circ$) for $i=1$. Suppose that
$\psi_1(u_1)=R_1$. As in the proof of Theorem~\ref{t convex expansion}, 
using Jensen's inequality, we obtain 
\begin{align*}
\int_t^{t+\omega}h_1(u_1(s),u_2(s))\,ds
&=
\int_t^{t+\omega}\Phi(u_1(s)^p,u_2(s)^p)\,ds\\
&\leq
\omega h_1\left(
\left(\frac{1}{\omega}\int_t^{t+\omega}u_1(s)^p\,ds\right)^{1/p},
\left(\frac{1}{\omega}\int_t^{t+\omega}u_2(s)^p\,ds\right)^{1/p}
\right)\\
&=
\omega h_1\left(
\frac{R_1}{\omega^{1/p}},
\frac{\psi_2(u_2)}{\omega^{1/p}}
\right)
\leq
\omega\overset{\sim}{h_1}.
\end{align*}
Consequently, by
 \eqref{u(t) sharp concav} for $i=1$, we estimate
\begin{align*}
T_1(u_1,u_2)(t)
&=
\int_t^{t+\omega}
H_1(t,s)h_1(u_1(s),u_2(s))\,ds
+
\int_t^{t+\omega}
H_1(t,s)g_1(s,u_1(s),u_2(s))\,ds\\
&\leq
\max_{s\in[t,t+\omega]}H_1(t,s)
\int_t^{t+\omega}h_1(u_1(s),u_2(s))\,ds
+
\overset{\sim}{g_1}
\int_t^{t+\omega}H_1(t,s)\,ds\\&
=\overset{\sim}{G_1}(t),
\end{align*}
which immediately implies
\begin{equation*}
\psi_1(T_1(u_1,u_2))
\le\psi_1\left(\overset{\sim}{G_1}\right)
< R_1.
\end{equation*}
Similar considerations yield that  $\psi_2(T_2(u_1,u_2))<R_2$ whenever $\psi_2(u_2)=R_2$,
 Theorem~\ref{teorema_index} gives our conclusion.
\end{proof}

\subsubsection{Expansion conditions}

For concave nonlinearities, we use the expansion
conditions {\rm (B)} of Theorem~\ref{teorema_index}, with $\varphi_i$,
$\psi_i$, $r_i$ and $R_i$ as in Theorem~\ref{t1}, that is,
\begin{equation*}
\varphi_i(w)=\|w\|_{L^p(0,\omega)},
\qquad
\psi_i(w)=\|w\|_\infty,
\qquad
r_i<\widetilde C_i(p)R_i
\quad (i=1,2).
\end{equation*}

\begin{theorem}\label{t concave expansion}
Assume that {\rm (H4)} holds and, in addition,

\begin{description}

\item[(H6)]
For $i=1,2$,
\begin{equation*}
\varphi_i(\overline{G}_i)<r_i \quad \,\, \text{ and }\,\, \underline{f}_i\,\overline{\mathcal H}_i>R_i.
\end{equation*}
\end{description}

Then system \eqref{siste} has at least one positive $\omega$-periodic solution
$(u_1,u_2)$ such that, for $i=1,2$,
\begin{equation*}
r_i\leq \|u_i\|_{L^p(0,\omega)}
\qquad\text{and}\qquad
\|u_i\|_\infty\leq R_i.
\end{equation*}
\end{theorem}

\begin{proof}
We apply Theorem~\ref{teorema_index}, now with condition {\rm (B)} for
$i=1,2$. 

 Let
$(u_1,u_2)\in\overline{K}_{rR}^{\varphi,\psi}$ be such that
$\varphi_1(u_1)=r_1$. As in the proof of Theorem~\ref{t1},
$u_1(t)\in[C_1r_1/\omega^{1/p},r_1/\widetilde C_1(p)]$ for all
$t\in\mathbb{R}$, so, by \eqref{u(t)},
\begin{equation*}
T_1(u_1,u_2)(t)
\leq
\max_{s\in[t,t+\omega]}H_1(t,s)
\int_t^{t+\omega}h_1(u_1(s),u_2(s))\,ds
+\overline{g}_1\int_t^{t+\omega}H_1(t,s)\,ds.
\end{equation*}
Applying Jensen's inequality \eqref{jensen2}, since $\varphi_2(u_2)\in[r_2,\omega^{1/p}R_2]$, we obtain
\begin{equation*}
\int_t^{t+\omega}h_1(u_1(s),u_2(s))\,ds
=\int_t^{t+\omega}\Phi(u_1(s)^p,u_2(s)^p)\,ds
\leq
\omega h_1\left(
\frac{r_1}{\omega^{1/p}},
\frac{\varphi_2(u_2)}{\omega^{1/p}}
\right)
\leq\omega\overline{h}_1.
\end{equation*}
Consequently,
\begin{equation*}
T_1(u_1,u_2)(t)\leq\overline{G}_1(t),
\qquad t\in[0,\omega],
\end{equation*}
which implies
\begin{equation*}
\varphi_1(T_1(u_1,u_2))
=\varphi_1(\overline{G}_1)
<r_1.
\end{equation*}
Similarly for $i=2.$

To verify (B)(2$^\circ$) for $i=1$, 
assume $\psi_1(u_1)=\|u_1\|_\infty=R_1$, and as in the proof of Theorem~\ref{t1},
$u_1(t)\in[C_1R_1,R_1]$ and $u_2(t)\in[C_2r_2/\omega^{1/p},R_2]$. Thus, 
\begin{equation*}
\|T_1(u_1,u_2)\|_\infty
\geq
T_1(u_1,u_2)(t_0)
=
\int_{t_0}^{t_0+\omega}
H_1(t_0,s)f_1(s,u_1(s),u_2(s))\,ds
\geq
\underline{f}_1\,\overline{\mathcal H}_1
>R_1.
\end{equation*}
Similarly for $i=2$.

 Conclusion is given by Theorem~\ref{teorema_index}.
\end{proof}

\begin{remark}\label{r general}
In Theorems~\ref{t1}, \ref{t convex expansion}, \ref{t concave} and
\ref{t concave expansion}, both components satisfy the same convexity or
concavity condition and the same type of boundary conditions. Other
combinations are possible. For each component, one may choose either of the
two conical annular sets, that is,
$(\varphi_i,\psi_i)=(\|\cdot\|_{L^p},\|\cdot\|_\infty)$ or
$(\varphi_i,\psi_i)=(\|\cdot\|_\infty,\|\cdot\|_{L^p})$, and either of the
compression or expansion conditions {\rm (A)} or {\rm (B)} of
Theorem~\ref{teorema_index}. Moreover, one component may satisfy a convexity
condition and the other a concavity condition, and different exponents $p_1$
and $p_2$ may be used for the two components. All these variants are proved
in the same way. However, they do not give equally sharp conditions. Jensen's
inequality \eqref{jensen2} is useful only on the part of the boundary defined
by the $L^p$ functional, and only when it goes in the required direction: it
gives lower estimates in the convex case and upper estimates in the concave
case. Otherwise, $h_i$ has to be estimated by its minimum or maximum over the
whole localization intervals, and the $L^p$ information is lost. 
\end{remark}
\section{Examples}

We first give some simple classes of nonlinearities for which the convexity
and concavity assumptions used above are easily verified. For simplicity, we
take $g_i\equiv0$, so $f_i=h_i$ $(i=1,2)$.

For the convex case, let $p>0$ and consider, for $i=1,2$,
\begin{equation*}
f_i(x,y)
=
\left(\alpha_i x^p+\beta_i y^p\right)^{q_i},
\qquad
\alpha_i,\beta_i>0,\quad q_i\geq1.
\end{equation*}
Then
\begin{equation*}
f_i\left(x^{1/p},y^{1/p}\right)
=
\left(\alpha_i x+\beta_i y\right)^{q_i},
\end{equation*}
which is a nonnegative convex function on $\mathbb{R}_+^2$. Another simple
example is
\begin{equation*}
f_i(x,y)=\alpha_i x^{q_i}+\beta_i y^{s_i},
\qquad
\alpha_i,\beta_i>0,\quad q_i,s_i\geq p,
\end{equation*}
since
\begin{equation*}
f_i\left(x^{1/p},y^{1/p}\right)
=
\alpha_i x^{q_i/p}+\beta_i y^{s_i/p}
\end{equation*}
is convex on $\mathbb{R}_+^2$. The first nonlinearity is of sublinear type
if $pq_i<1$ and of superlinear type if $pq_i>1$, and the same holds for the
second one if $q_i,s_i<1$, respectively $q_i,s_i>1$. Accordingly,
Theorem~\ref{t1} or Theorem~\ref{t convex expansion} is the appropriate
result.

For the concave case, let $p>0$ and consider
\begin{equation*}
f_i(x,y)
=
\left(\alpha_i x^p+\beta_i y^p\right)^{q_i},
\qquad
\alpha_i,\beta_i>0,\quad 0<q_i\leq1.
\end{equation*}
Then
\begin{equation*}
f_i\left(x^{1/p},y^{1/p}\right)
=
\left(\alpha_i x+\beta_i y\right)^{q_i},
\end{equation*}
which is nonnegative and concave on $\mathbb{R}_+^2$. A coupled example is
\begin{equation*}
f_i(x,y)=\alpha_i x^{q_i}y^{s_i},
\qquad
\alpha_i>0,\quad q_i,s_i>0,\quad q_i+s_i\leq p,
\end{equation*}
since
\begin{equation*}
f_i\left(x^{1/p},y^{1/p}\right)
=
\alpha_i x^{q_i/p}y^{s_i/p}
\end{equation*}
is concave on $\mathbb{R}_+^2$, as $q_i/p+s_i/p\leq1$. Similarly,
Theorem~\ref{t concave} or Theorem~\ref{t concave expansion} applies,
depending on whether these nonlinearities are of sublinear or superlinear
type.

Nonlinearities of the form
\begin{equation*}
f_1(t,x,y)
=
\frac{b_1xy}{(1+\mu x)(1+\nu y)},
\qquad
f_2(t,x,y)
=
\frac{b_2xy}{(1+\mu x)(1+\nu y)},
\qquad b_1,b_2,\mu,\nu>0,
\end{equation*}
arise in Bazykin-type models \cite{ba}. For $p=2$, the mappings
\begin{equation*}
(x,y)\mapsto
f_i\left(t,x^{1/2},y^{1/2}\right),
\qquad i=1,2,
\end{equation*}
are concave on $\mathbb{R}_+^2$. Indeed, let
\begin{equation*}
\Phi(x,y)
:=
\frac{x^{1/2}y^{1/2}}
{(1+\mu x^{1/2})(1+\nu y^{1/2})}.
\end{equation*}
For $x,y>0$, a direct computation gives
\begin{align*}
\Phi_{xx}(x,y)
&=
-\frac{y^{1/2}(1+3\mu x^{1/2})}
{4x^{3/2}(1+\mu x^{1/2})^3(1+\nu y^{1/2})}<0,
\\
\Phi_{yy}(x,y)
&=
-\frac{x^{1/2}(1+3\nu y^{1/2})}
{4y^{3/2}(1+\mu x^{1/2})(1+\nu y^{1/2})^3}<0,
\\
\Phi_{xy}(x,y)
&=
\frac{1}
{4x^{1/2}y^{1/2}(1+\mu x^{1/2})^2(1+\nu y^{1/2})^2},
\end{align*}
and
\begin{equation*}
\det \begin{bmatrix}
    \Phi_{xx}(x,y) & \Phi_{xy}(x,y)\\
    \Phi_{xy}(x,y)& \Phi_{yy}(x,y)
\end{bmatrix}
=
\frac{
3\left(
\mu x^{1/2}+\nu y^{1/2}+3\mu\nu x^{1/2}y^{1/2}
\right)}
{16xy(1+\mu x^{1/2})^4(1+\nu y^{1/2})^4}
>0.
\end{equation*}
Thus, the Hessian of $\Phi$ is negative definite on $(0,\infty)^2$, so $\Phi$
is concave on $(0,\infty)^2$ and, by continuity, on $\mathbb{R}_+^2$. Since
\begin{equation*}
f_i\left(t,x^{1/2},y^{1/2}\right)=b_i\Phi(x,y),
\qquad i=1,2,
\end{equation*}
condition {\rm (H4)} holds with $p=2$, $h_i=f_i$ and $g_i\equiv0$. Hence
Theorem~\ref{t concave} applies to such systems whenever conditions
{\rm (A1)} and {\rm (A2)} hold.

These conditions can be checked explicitly, for instance, when the
coefficients $a_i$ are constant. Let $a_i(t)\equiv a_i>0$ $(i=1,2)$. Then
\begin{equation*}
H_i(t,s)=\frac{e^{a_i(s-t)}}{e^{a_i\omega}-1},
\qquad
C_i=e^{-a_i\omega},
\qquad
\overline{\mathcal H}_i=\frac{1}{a_i},
\qquad
\max_{s\in[t,t+\omega]}H_i(t,s)=M_i:=\frac{e^{a_i\omega}}{e^{a_i\omega}-1}.
\end{equation*}
Assume that
\begin{equation}\label{baz cond}
b_iC_i>a_i\bigl(\sqrt{\mu}+\sqrt{\nu}\bigr)^2,
\qquad i=1,2,
\end{equation}
and choose $r_i:=1/(C_i\sqrt{\mu\nu})$. Since $f_i$ is increasing in $x$ and
$y$, and $C_1r_1=C_2r_2=1/\sqrt{\mu\nu}$, we have
\begin{equation*}
\underset{\sim}{f_i}\,\overline{\mathcal H}_i
=
\frac{1}{a_i}f_i\left(t,\frac{1}{\sqrt{\mu\nu}},\frac{1}{\sqrt{\mu\nu}}\right)
=
\frac{b_i}{a_i\sqrt{\mu\nu}\,\bigl(\sqrt{\mu}+\sqrt{\nu}\bigr)^2}
>
r_i,
\end{equation*}
by \eqref{baz cond}, so the first condition in (H5) holds. Since $g_i\equiv0$ and
$f_i<b_i/(\mu\nu)$, the second condition required by (H5) reduces to
$\omega^{3/2}\overset{\sim}{h_i}M_i<R_i$, which holds whenever
\begin{equation*}
R_i\geq\frac{\omega^{3/2}M_ib_i}{\mu\nu}
\qquad\text{and}\qquad
R_i>\omega^{1/2}r_i.
\end{equation*}

For example, let $\omega=1$, $a_1=a_2=1$, $\mu=\nu=1$ and $b_1=b_2=12$. Then
$C_i=e^{-1}$, $M_i=e/(e-1)$, and \eqref{baz cond} holds, since
$12e^{-1}\approx4.41>4$. With $r_i=e$ and $R_i=20$, we have
\begin{equation*}
\underset{\sim}{f_i}\,\overline{\mathcal H}_i=f_i(t,1,1)=3>e,
\qquad
\overset{\sim}{h_i}M_i
=\frac{12\cdot 20^2}{21^2}\cdot\frac{e}{e-1}\approx17.2<20,
\end{equation*}
and $\omega^{1/2}r_i=e<20$. Hence the system
\begin{equation*}
\begin{cases}
u_1'(t)+u_1(t)=\dfrac{12\,u_1(t)u_2(t)}{(1+u_1(t))(1+u_2(t))},\\[3mm]
u_2'(t)+u_2(t)=\dfrac{12\,u_1(t)u_2(t)}{(1+u_1(t))(1+u_2(t))},
\end{cases}
\qquad t\in\mathbb{R},
\end{equation*}
has a positive $1$-periodic solution $(u_1,u_2)$ such that
\begin{equation*}
\|u_i\|_\infty\geq e,
\qquad
\|u_i\|_{L^2(0,1)}\leq20,
\qquad i=1,2.
\end{equation*}
For a different analysis of Bazykin-type systems and the localization of their
positive periodic solutions, we refer to \cite{andra_stan}.
\section*{Acknowledgments}
The author warmly thanks Jorge Rodr\'iguez-L\'opez (Universidade de Santiago
de Compostela) for reading the manuscript and for his insightful comments and
suggestions, which improved the paper. 



\end{document}